\documentclass{amsart}
\usepackage{xcolor,enumerate}       % blackboard math symbols
 \definecolor{darkgreen}{rgb}{0,0.5,0}
\usepackage{blindtext}
\usepackage{mathtools}
\usepackage{tikz}
\usetikzlibrary{arrows.meta,calc,positioning,decorations.pathmorphing}

\usepackage[T1]{fontenc}    % use 8-bit T1 fonts
\usepackage{hyperref}       % hyperlinks
\usepackage{url}            % simple URL typesetting
\usepackage{amsmath,amssymb}
\usepackage{amsmath,mathrsfs,bm}
\usepackage{parskip}
\usepackage{paralist}
\usepackage{hyperref}
\usepackage{bigints}
\usepackage{graphicx}     % For including images
\usepackage{subcaption}   % For subfigures with individual captions\textbf{}
\usepackage{caption}
\usepackage{graphicx} % Required for inserting images
\usepackage{comment}
\usepackage{mathrsfs}

\usepackage{lipsum}
\usepackage{amsfonts}
\usepackage{epstopdf}
\usepackage{cite}
\usepackage{amsmath,amssymb,amsfonts}
\usepackage{algorithmic}
\usepackage{graphicx}
\usepackage{textcomp}
\usepackage{comment}
\usepackage{color}
\usepackage{subcaption}
\usepackage{float}

\newcommand{\R}{\mathbb{R}}
\newcommand{\E}{\mathbb{E}}
\newcommand{\Prob}{\mathbb{P}}
\newcommand{\F}{\mathcal{F}}
\newcommand{\norm}[1]{\lVert #1\rVert}
\newtheorem{assumption}{Assumption}
\newtheorem{definition}{Definition}
\newtheorem{lemma}{Lemma}
\newtheorem{proposition}{Proposition}
\newtheorem{problem}{Problem}
\newtheorem{theorem}{Theorem}
\newtheorem{corollary}{Corollary}
\newtheorem{remark}{Remark}
\newtheorem{example}{Example}

\title[Sequential Probabilistic Tubes for Discrete-Time Systems with Multiplicative Sub-Gaussian Noise]{Sequential Probabilistic Tubes for Discrete-Time Systems with Multiplicative Sub-Gaussian Noise}

\author{Daniel Owusu Adu, Zuhui Xiao and Yongxin Chen}

\begin{document}

\maketitle

%%%%%%%%%%%%%%%%%%%%%%%%%%%%%%%%%%%%%%%%%%%%%%%%%%%%%%%%%%%%%%%%%%%%%%%%%%%%%%%%
\begin{abstract}
We study probabilistic reachable tubes for discrete-time nonlinear systems with multiplicative sub-Gaussian noise. State-dependent noise couples deviation from a nominal trajectory with future noise amplitude and can produce heavy-tailed states. We develop two sequential constructions under shared assumptions. Direct propagation uses one-step norm concentration and the triangle inequality to give a simple, transparent radius recursion. Stopping-time localized AMGF propagation uses more elaborate moment analysis to preserve quadratic propagation, yielding no larger certified radii under identical parameters. Both constructions certify simultaneous reachability at every finite horizon and confidence level without a small-gain feasibility restriction. We establish their radius ordering and sufficient finite-horizon boundedness conditions. A Gaussian multiplicative example proves that the worst-case confidence exponent $T/2$ at a fixed horizon $T$ is unavoidable and is attained by both constructions. Nonlinear multidimensional dynamics and an advertising-response model illustrate the methods' applicability, conservatism, and practical interpretation.
\end{abstract}

%\begin{IEEEkeywords}
%Stochastic systems, reachability, concentration inequalities, multiplicative noise, uncertain systems.
%\end{IEEEkeywords}

%%%%%%%%%%%%%%%%%%%%%%%%%%%%%%%%%%%%%%%%%%%%%%%%%%%%%%%%%%%%%%%%%%%%%%%%%%%%%%%%
\section{INTRODUCTION}\label{sec:introduction}
Planning with a stochastic dynamical model requires more than predicting a nominal trajectory. A planned input schedule may produce a desirable noise-free response, yet random deviations can violate operating limits during execution. The relevant question is therefore whether the entire state trajectory will remain within acceptable bounds over the planning horizon. Probabilistic reachable tubes answer this question by enclosing the state at all prescribed times on a single event of probability at least $1-\delta$. If the tube lies within the operating limits, it certifies their simultaneous satisfaction under the model. Such certificates support safety verification~\cite{LJC24,LJC26b} and evaluation of candidate input schedules before implementation.

Advertising-response dynamics provide a concrete motivation. Advertising affects sales over time through current sales and remaining market potential~\cite{VW57,Sethi77}, so campaign planning requires an envelope over the full campaign, not merely separate weekly confidence intervals. In our illustrative model, a component of sales shocks is proportional to current sales: a fixed relative perturbation has a larger absolute effect at higher sales. A campaign therefore changes both the nominal response and subsequent uncertainty. A simultaneous sales envelope can be checked against sales targets and capacity thresholds; the proportional-shock assumption is a modeling choice, not an empirical claim about all markets.

State-dependent disturbances also arise in financial and robotic models~\cite{BS73,All+26}. We study the general system
\begin{equation}\label{eq:sys}
X_{t+1} = f_0(X_t,d_t,t) + G(X_t,t)\,w_t ,
\end{equation}
where $w_t$ is sub-Gaussian (its projections have Gaussian-type tail bounds) and the noise gain $\norm{G(x,t)}$ has at most linear growth in $\norm{x}$. The objective is a computable, trajectory-dependent tube for a prescribed finite horizon, including when a contractive global drift bound is unavailable.

The difficulty is that light-tailed innovations need not produce light-tailed state deviations. State dependence can create an amplification loop in~\eqref{eq:sys}: a large deviation can increase the noise gain and thereby amplify future deviations. Concentration-based reachability methods propagate the averaged moment generating function (AMGF) around a nominal trajectory~\cite{JLC25,LJC26a}. For additive sub-Gaussian noise, a deterministic noise-scale bound permits direct propagation, and the sharp worst case scaling $O(\sqrt{\log(1/\delta)})$ in the confidence dependence~\cite{LJC26a}; non-additive extensions are studied in~\cite{ALC26}. With an unbounded state-dependent gain $G$ in~\eqref{eq:sys}, however, the conditional noise scale is random and the deviation's AMGF can become infinite (Proposition~\ref{prop:tails}). Concentration results for contractive stochastic approximation also identify heavier tails under multiplicative noise~\cite{CMZ25,Cha26}. Their focus is concentration around a fixed point, whereas we seek finite-horizon geometric tubes without assuming contractive drift.

We address this obstacle through two sequential constructions using established concentration and probability tools. The direct method bounds each noise increment and propagates its magnitude by the triangle inequality. The localized method uses a stopping time to bound the noise gain along a deterministic, time-varying tube while retaining quadratic AMGF propagation. 
One can also address this amplification loop in~\eqref{eq:sys} using a constant localization radius similar to the sequential localized method. However, the latter requires a global self-consistency inequality, leading to a small-gain feasibility test that can fail. In contrast, neither sequential theorem requires a small-gain test; these conditions only bound radius growth. Their radii are computed by explicit forward recursions and exist for every finite horizon.  

%the two sequential constructions developed here require no such feasibility test: t

%Unlike a constant localization radius requiring a global self-consistency inequality, both boundaries are constructed forward without a fixed-point feasibility test. They offer different levels of analytical simplicity and sharpness under the same assumptions.

\emph{Contributions.}  (i)~We develop a direct construction using one-step concentration and the triangle inequality (Theorem~\ref{thm:direct}), and a stopping-time localized AMGF construction (Theorem~\ref{thm:loc}). (ii)~We establish their radius ordering and sufficient boundedness conditions (Corollary~\ref{cor:props}), and a Gaussian product example proves the matching worst-case confidence exponent $T/2$ (Proposition~\ref{prop:tails}). (iii)~A nonlinear vector benchmark tests generality under noncontractive drift bounds and exposes conservatism; an advertising-response example demonstrates practical usefulness. For the scalar monotone advertising model, two nominal trajectories give a certified outer approximation of the coupled reachable set.

\emph{Notation.} $T$ denotes a prescribed horizon; $t,k,m$ are time indices. $\norm{\cdot}$ is the Euclidean norm or the induced matrix norm; $\mathbb{S}^{n-1}$ is the unit sphere in $\R^n$; $\F_t=\sigma(w_0,\dots,w_{t-1})$; $\mathcal{B}(r)=\{z:\norm{z}\le r\}$; $\oplus$ is the Minkowski sum.

\section{Problem Setup and Preliminaries}\label{sec:setup}

We fix a deterministic initial state and a deterministic input schedule before sampling the noise; adaptive input policies are outside the present formulation. The initial state $X_0=x_0$ lies in a compact set $\mathcal{X}_0\subset\R^n$, the input $d_t\in\R^p$ lies in a compact set $\mathcal{U}$, and the noise $w_t\in\R^m$ can be unbounded.

\begin{assumption}\label{ass:lip}
For each $t$, $f_0(\cdot,\cdot,t)$ is continuous and there is $L_t\ge0$ with $\norm{f_0(x,d,t)-f_0(y,d,t)}\le L_t\norm{x-y}$ for all $x,y\in\R^n$ and $d\in\mathcal{U}$.
\end{assumption}

\begin{assumption}\label{ass:gain}
For each $t$, $G(\cdot,t)$ is Borel measurable and there are $g_{0,t},g_{1,t}\ge0$ with $\norm{G(x,t)}\le g_{0,t}+g_{1,t}\norm{x}$ for all $x\in\R^n$.
\end{assumption}

\begin{assumption}\label{ass:noise}
The $w_t$ are independent, zero-mean, and $\E[e^{\lambda\langle \ell,w_t\rangle}]\le e^{\lambda^2\sigma_t^2/2}$ for all $\lambda\in\R$ and $\ell\in\mathbb{S}^{m-1}$.
\end{assumption}

Assumption~\ref{ass:lip} requires Lipschitz continuity only in the state; the dependence on $d$ may be merely continuous, which admits bilinear state--input models such as the one in Section~\ref{sec:app}.

The nominal trajectory $x_{t+1}=f_0(x_t,d_t,t)$, $x_0=X_0$, is obtained by removing the noise while keeping the same inputs. It provides a computable reference for each schedule; for nonlinear dynamics, the nominal trajectory need not equal the mean state, i.e., in general $x_t\neq \E X_t$. The deviation $e_t:=X_t-x_t$ obeys
\begin{equation}\label{eq:dev}
e_{t+1}=\beta_t(e_t)+G(x_t+e_t,t)\,w_t,\quad e_0=0,
\end{equation}
where $\beta_t(e):=f_0(x_t+e,d_t,t)-f_0(x_t,d_t,t)$ satisfies $\norm{\beta_t(e)}\le L_t\norm{e}$. With $b_t(x_t):=g_{0,t}+g_{1,t}\norm{x_t}$, Assumption~\ref{ass:gain} gives
\begin{equation}\label{eq:gainbound}
\norm{G(x_t+e,t)}\le b_t(x_t)+g_{1,t}\norm{e}.
\end{equation}
The dependence of $b_t$ on $\norm{x_t}$ makes every radius below depend on the nominal trajectory.
\begin{problem}\label{eq: problem}
Given $x_0 \in \mathcal{X}_0$ and $\vec{d}_k=(d_0,\dots,d_{k-1})\in\mathcal{U}^k$, let $x_k = x_k(x_0, \vec{d}_k)$ be the corresponding nominal trajectory. For a prescribed finite-time horizon $T$ and failure probability $\delta$, we seek deterministic radii $r_k = r_k(x_0, \vec{d}_k)$, where $k=0, \dots, T$, satisfying
\begin{equation}\label{eq:tubegoal}
\Prob\bigl(X_k\in\{x_k\}\oplus\mathcal B(r_k),\, \forall 0\le k\le T\bigr)\ge1-\delta.
\end{equation}    
\end{problem}
Thus, a single noise realization stays within the entire tube with high probability. Separate bounds at each time do not by themselves imply this simultaneous guarantee. The following definition concerns a set covering all admissible choices at one time.

\begin{definition}\label{def: PRS}
A set $\mathcal{T}_{\delta,t}$ is a $\delta$-probabilistic reachable set ($\delta$-PRS) at time $t$ if $\Prob(X_t\in\mathcal{T}_{\delta,t})\ge1-\delta$ for every $x_0\in\mathcal{X}_0$ and $\vec{d}_t=(d_0,\dots,d_{t-1})\in\mathcal{U}^t$.
\end{definition}
%Note that once one finds a $\delta$-PRS $\mathcal T_{\delta,t}$ its enlargement will also be a $\delta$-PRS. As a result our goal is to obtain a $\delta$-PRS that is tight as possible.  We now give our problem statement.
%\begin{problem}\label{eq: problem}
%Find as tight as possible a $\delta$-PRS for~\eqref{eq:sys}.    
%\end{problem}
The relationship between Problem~\ref{eq: problem} and Definition~\ref{def: PRS} is the following:%following is a sufficient condition for constructing a $\delta$-PRS.

\begin{lemma}\label{lem:union}
Let $(x_0,\vec{d}_t)\mapsto r_t(x_0,\vec{d}_t)\ge0$ be continuous on $\mathcal{X}_0\times\mathcal{U}^t$ with 
\begin{equation}\label{eq: sufficient_condition_for_radius}
\Prob(\norm{e_t}\le r_t(x_0,\vec{d}_t))\ge1-\delta,\quad\text{for each $(x_0,\vec{d}_t)$.} 
\end{equation}
Then $\mathcal{T}^{\cup}_{\delta,t}:=\bigcup_{(x_0,\vec{d}_t)}\{x_t(x_0,\vec{d}_t)\}\oplus\mathcal{B}(r_t(x_0,\vec{d}_t))$ is a compact $\delta$-PRS, and $\mathcal{T}^{\cup}_{\delta,t}\subseteq\mathcal{R}_t\oplus\mathcal{B}(\sup r_t)$, where $\mathcal{R}_t$ is the nominal reachable set.
\end{lemma}
\begin{proof}
By Assumption~\ref{ass:lip}, $(x_0,\vec{d}_t)\mapsto x_t(x_0,\vec{d}_t)$ is continuous. Hence, $\mathcal{T}^{\cup}_{\delta,t}$ is the image of the compact set $\mathcal{X}_0\times\mathcal{U}^t\times\mathcal{B}(1)$ under the continuous map $(x_0,\vec{d}_t,z)\mapsto x_t(x_0,\vec{d}_t)+r_t(x_0,\vec{d}_t)z$. Thus, $\mathcal{T}^{\cup}_{\delta,t}$ is compact and measurable. For each $(x_0,\vec{d}_t)$, we have $\{\norm{e_t}\le r_t\}\subseteq\{X_t\in\mathcal{T}^{\cup}_{\delta,t}\}$. The inclusion holds term by term.
\end{proof}

Geometrically, Lemma~\ref{lem:union} attaches to each nominal endpoint $x_t(x_0,\vec{d}_t)$ a ball of radius $r_t(x_0,\vec{d}_t)$. %  depends on the initial state and the input schedule. 
For any $(x_0,\vec{d}_t)$, on the event $\{\|e_t\| \le r_t(x_0,\vec{d}_t)\}$, we have $X_t \in \{x_t(x_0,\vec{d}_t)\} \oplus \mathcal{B}\bigl(r_t(x_0,\vec{d}_t)\bigr)
\subseteq \mathcal{T}^{\cup}_{\delta,t}$
and therefore $\mathbb{P}\bigl(X_t \in \mathcal{T}_{\delta,t}^{\cup}\bigr)
\ge \mathbb{P}\bigl(\|e_t\| \le r_t(x_0,\vec{d}_t)\bigr)
\ge 1-\delta$.
Hence, once we characterize the radius in~\eqref{eq: sufficient_condition_for_radius}, the coupled set $\mathcal{T}_{\delta,t}^{\cup}$ follows via the union construction. Replacing all radii by their supremum enlarges every ball and loses the coupling between location and noise amplitude; computing the coupled union $\mathcal{T}_{\delta,t}^{\cup}$ may still require an outer approximation.

%This is a guarantee for every fixed choice $(x_0,\vec{d}_t)$, not a single event asserted to cover all schedules simultaneously.  
%For any chosen $(x_0,\vec{d}_t)$, the union contains that particular ball, so its probability guarantee follows without a union bound over schedules. This is a guarantee for every fixed choice, not a single event asserted to cover all schedules simultaneously. Replacing all radii by their supremum enlarges every ball and loses the coupling between location and noise amplitude; computing the coupled union may still require an outer approximation.

\emph{From directional moments to a norm bound.} 
Constructing the radius in~\eqref{eq: sufficient_condition_for_radius} requires a Euclidean-norm bound and Assumption~\ref{ass:noise} controls exponential moments of individual projections. The AMGF averages over directions to give a radial quantity that supports both norm concentration and propagation through nonlinear drift. For $z\in\R^n$ and $\lambda\in\R$, let $\Phi_\lambda(z):=\E_{\ell\sim\mathrm{Unif}(\mathbb{S}^{n-1})}e^{\lambda\langle\ell,z\rangle}$, and let $A_X(\lambda):=\E\,\Phi_\lambda(X)$ be the AMGF of a random vector $X$~\cite{JLC25,LJC26a}. We recall the following properties.%The following is key in constructing the radius~\eqref{eq: sufficient_condition_for_radius}. %The AMGF converts the directional moments to Euclidean-norm bound.
\begin{lemma}[\cite{LJC26a,LPC25}]\label{lem:amgf}
(a)~$\Phi_\lambda(z)\ge1$, $\Phi_\lambda(cz)=\Phi_{c\lambda}(z)$, and $\Phi_\lambda(z)$ depends on $z$ only through $\norm{z}$, nondecreasingly, and is nondecreasing in $|\lambda|$.
(b)~If $A_X(\lambda)\le e^{\lambda^2\rho^2/2}$ for all $\lambda$, then $\Prob(\norm{X}\le\rho\sqrt{K_\delta})\ge1-\delta$ for every $\varepsilon\in(0,1)$, where
\begin{equation}\label{eq:K}
K_\delta:=\tfrac{n}{\varepsilon^2}\log\tfrac{1}{1-\varepsilon^2}+\tfrac{2}{\varepsilon^2}\log\tfrac1\delta .
\end{equation}
\end{lemma}

The proxy $\rho^2$ in Lemma~\ref{lem:amgf}(b) bounds exponential moments; it is not necessarily an actual variance. Multiplication by $\sqrt{K_\delta}$ converts this scale into a norm radius $r=\rho\sqrt{K_\delta}$. In~\eqref{eq:K}, the dimension $n$ accounts for the vector norm, $\delta$ specifies the allowed failure probability, and $\varepsilon$ is a deterministic tuning parameter. In particular, smaller $\delta$ enlarges the certified radius. %From~\eqref{eq:dev}, 
%The radial monotonicity in part~Lemma~\ref{lem:amgf}(a) gives $\Phi_\lambda(\beta_k(e))\le\Phi_{L_k\lambda}(e)$ even when nonlinear drift changes the direction of $e$. 
The following lemma is key.

\begin{lemma}\label{lem:cond}
Let $\mathcal{G}$ be a $\sigma$-algebra, $z\in\R^n$ and $H\in\R^{n\times m}$ be $\mathcal{G}$-measurable with $\norm{H}\le\rho$ a.s., and let $w$ be independent of $\mathcal{G}$ and satisfy Assumption~\ref{ass:noise} with proxy $\sigma^2$. Then $\E[\Phi_\lambda(z+Hw)\,|\,\mathcal{G}]\le e^{\lambda^2\sigma^2\rho^2/2}\,\Phi_\lambda(z)$.
\end{lemma}
\begin{proof}
For $\ell\in\mathbb{S}^{n-1}$, we have that $\langle\ell,Hw\rangle=\langle H^\top\ell,w\rangle$ and $\norm{H^\top\ell}\le\rho$ hold. Therefore,  from Assumption~\ref{ass:noise}, we get that 
\[
\E[e^{\lambda\langle\ell,Hw\rangle}|\mathcal{G}]\le e^{\lambda^2\sigma^2\rho^2/2}.
\]
Multiply by $e^{\lambda\langle\ell,z\rangle}$ and average over $\ell$ (Fubini).
\end{proof}

\section{Sequential Probabilistic Tubes}\label{sec:tubes}

Fix a horizon $T\ge1$, $\delta,\varepsilon\in(0,1)$, a nominal trajectory, and set
\begin{equation}\label{eq:Kt}
K:=K_{\delta/T}=K_\delta+\tfrac{2}{\varepsilon^2}\log T .
\end{equation}

\subsection{Direct Sequential Construction}
The first construction bounds each new noise increment and adds its magnitude to the propagated radius.
\begin{theorem}[Direct sequential tube]\label{thm:direct}
Under Assumptions~\ref{ass:lip}--\ref{ass:noise}, let $r^{\mathrm{dir}}_0=0$ and
\begin{equation}\label{eq:triangle}
r^{\mathrm{dir}}_{k+1}=L_kr^{\mathrm{dir}}_k+\sqrt K\,\sigma_k(b_k(x_k)+g_{1,k}r^{\mathrm{dir}}_k).
\end{equation}
Then $\Prob(\norm{e_k}\le r^{\mathrm{dir}}_k,\, \forall k\le T)\ge1-\delta$.
\end{theorem}
\begin{proof}
Let $E_k=\{\norm{e_j}\le r^{\mathrm{dir}}_j,\ 0\le j\le k\}$ and $H_k=\mathbf1_{E_k}G(X_k,k)$. Both are $\F_k$-measurable, and~\eqref{eq:gainbound} gives $\norm{H_k}\le\rho_k:=b_k(x_k)+g_{1,k}r^{\mathrm{dir}}_k$ everywhere. Lemma~\ref{lem:cond} with $z=0$, followed by Lemma~\ref{lem:amgf}(b) applied conditionally, yields
\[
\Prob\bigl(\norm{H_kw_k}>\sqrt K\,\sigma_k\rho_k\mid\F_k\bigr)\le\delta/T.
\]
The concentration constant uses the state dimension $n$, since $H_kw_k\in\R^n$. If $\sigma_k\rho_k=0$, the increment is zero almost surely and the same bound holds. On $E_k$, the triangle inequality gives $\norm{e_{k+1}}\le L_kr^{\mathrm{dir}}_k+\norm{H_kw_k}$. Thus $E_k\setminus E_{k+1}\subset\{\norm{H_kw_k}>\sqrt K\,\sigma_k\rho_k\}$. Taking expectations and summing these first-exit probabilities, with $\Prob(E_0)=1$, gives $\Prob(E_T^c)\le\sum_{k<T}\delta/T=\delta$.
\end{proof}

This proof uses AMGF only as a tool for one-step norm concentration; it does not propagate the deviation's AMGF. The recursion is transparent, but adds drift and noise magnitudes linearly, with factor $\Lambda_k=L_k+\sqrt K\,\sigma_kg_{1,k}$. Other one-step tail bounds could motivate extensions; both theorems here use the same sub-Gaussian assumptions.

\subsection{Stopping-Time Localized Construction}
\emph{Why unlocalized AMGF propagation fails.} For additive noise, $e_{k+1}=\beta_k(e_k)+G_kw_k$ with deterministic $G_k$, Lemmas~\ref{lem:amgf}--\ref{lem:cond} give %$\E[\Phi_\lambda(e_{k+1})\mid\F_k]\le e^{\lambda^2\sigma_k^2\norm{G_k}^2/2}\Phi_{L_k\lambda}(e_k)$.
%\begin{comment}
\begin{equation*}%\label{eq:additive_cond}
\E[\Phi_\lambda(e_{k+1})\mid\F_k]
\le e^{\lambda^2\sigma_k^2\norm{G_k}^2/2}\Phi_{L_k\lambda}(e_k).
\end{equation*}    
%\end{comment}
The exponential factor is deterministic, so taking expectations permits direct iteration of the AMGF bound. With multiplicative noise, the same conditional calculation and~\eqref{eq:gainbound} instead give
\begin{equation*}%\label{eq:multiplicative_cond}
\begin{split}
\E[\Phi_\lambda(e_{k+1})\mid\F_k]
\le {}&e^{\lambda^2\sigma_k^2(b_k(x_k)+g_{1,k}\norm{e_k})^2/2}\Phi_{L_k\lambda}(e_k).
%\\&\hspace{8mm}\cdot.
\end{split}
\end{equation*}
Here $e_k$ is known conditionally on $\F_k$, but is random before conditioning. The exponential factor cannot be extracted from the unconditional expectation, so the deterministic proxy recursion does not close. Indeed, the unlocalized AMGF can become infinite (Section~\ref{sec:tails}).

\emph{Localization strategy.} As long as the deviation remains inside the deterministic radius $r_k$, its noise gain is at most $b_k(x_k)+g_{1,k}r_k$. We use this bound only before the first exit. An auxiliary process retains the deviation through the exit, including the overshoot, and is set to zero afterward. Its AMGF can be propagated using deterministic noise bounds; retaining the overshoot makes each first-exit event detectable. Allocating failure probability $\delta/T$ to each possible exit time will establish~\eqref{eq:tubegoal}.

\begin{theorem}[Localized sequential tube]\label{thm:loc}
Under Assumptions~\ref{ass:lip}--\ref{ass:noise}, let $r^{\mathrm{loc}}_0=0$ and
\begin{equation}\label{eq:locrec}
r^{\mathrm{loc}}_{k+1}=\sqrt{L_k^2(r^{\mathrm{loc}}_k)^2+K\sigma_k^2\big(b_k(x_k)+g_{1,k}r^{\mathrm{loc}}_k\big)^2}.
\end{equation}
Then $\Prob\big(\norm{e_k}\le r^{\mathrm{loc}}_k\ \forall k\le T\big)\ge1-\delta$.
\end{theorem}
\begin{proof}
\emph{Pre-exit gain bound.} Set $\tau=\inf\{0\le k\le T:\norm{e_k}>r^{\mathrm{loc}}_k\}$, with $\inf\varnothing=\infty$, and $\bar e_k=e_k\mathbf1\{k\le\tau\}$. For $k<T$,
\[
\bar e_{k+1}=z_k+H_kw_k,\qquad
\begin{aligned}
z_k&=\mathbf1\{\tau>k\}\beta_k(\bar e_k),\\
H_k&=\mathbf1\{\tau>k\}G(x_k+\bar e_k,k).
\end{aligned}
\]
Both coefficients are $\F_k$-measurable. On $\{\tau>k\}$, we have that $\norm{\bar e_k}\le r^{\mathrm{loc}}_k$ gives $\norm{H_k}\le\rho_k:=b_k(x_k)+g_{1,k}r^{\mathrm{loc}}_k$ and $\norm{z_k}\le L_k\norm{\bar e_k}$. 

\emph{Conditional AMGF propagation.}  On $\{\tau>k\}$,  Lemmas~\ref{lem:amgf}--\ref{lem:cond} give 
\begin{equation}\label{eq:killed_cond}
\E[\Phi_\lambda(\bar e_{k+1})\mid\F_k]
\le e^{\lambda^2\sigma_k^2\rho_k^2/2}\Phi_{L_k\lambda}(\bar e_k).
\end{equation}
On $\{\tau\le k\}$, the next killed deviation is zero, so the left side equals $\Phi_\lambda(0)=1$. The right side is at least one by Lemma~\ref{lem:amgf}(a); hence~\eqref{eq:killed_cond} holds on this branch as well, even at $k=\tau$ when $\bar e_k$ retains the overshoot. This process is killed after exit, not frozen at the exit value. 

\emph{Deterministic proxy recursion.} Taking expectations in~\eqref{eq:killed_cond} yields
\[
A_{\bar e_{k+1}}(\lambda)\le e^{\lambda^2\sigma_k^2\rho_k^2/2}A_{\bar e_k}(L_k\lambda).
\]
Since $A_{\bar e_0}\equiv1$, induction gives $A_{\bar e_m}(\lambda)\le e^{\lambda^2\Psi_m/2}$, where $\Psi_0=0$ and $\Psi_{m+1}=L_m^2\Psi_m+\sigma_m^2\rho_m^2$. Equation~\eqref{eq:locrec} gives $(r^{\mathrm{loc}}_m)^2=K\Psi_m$, so Lemma~\ref{lem:amgf}(b) at level $\delta/T$ implies $\Prob(\norm{\bar e_m}>r^{\mathrm{loc}}_m)\le\delta/T$. 

\emph{First-exit bound.} On $\{\tau=m\}$, since $\bar e_m=e_m$ and $\norm{e_m}>r^{\mathrm{loc}}_m$, we get that $\{\tau=m\}\subseteq\{\norm{\bar e_m}>r^{\mathrm{loc}}_m\}$.
Since $e_0=r^{\mathrm{loc}}_0=0$, $\tau\ge1$, we get that
\[
\Prob(\exists k\le T:\norm{e_k}>r^{\mathrm{loc}}_k)
=\sum_{m=1}^T\Prob(\tau=m)\le T(\delta/T)=\delta.
\]
\end{proof}

%In the discussion and examples below, we also write $r_k=r_k^{\mathrm{loc}}$. 
We state here that, the identity $(r^{\mathrm{loc}}_{k+1})^2=L_k^2(r^{\mathrm{loc}}_k)^2+K\sigma_k^2\rho_k^2$ preserves quadratic propagation with deterministic $\rho_k$. However, since $\rho_k=b_k(x_k)+g_{1,k}r^{\mathrm{loc}}_k$ depends on the preceding radius, it is not a linear superposition of independent disturbances.

\begin{corollary}\label{cor:props}
Under Assumptions~\ref{ass:lip}--\ref{ass:noise}, with the fixed horizon and confidence constant of Theorem~\ref{thm:loc}:
\begin{enumerate}
    \item[(a)] For the same nominal trajectory, coefficient bounds, tuning parameter $\varepsilon$, and confidence allocation $\delta/T$, it holds that $r_k^{\mathrm{loc}}\le r^{\mathrm{dir}}_k$ for all $k\le T$.
    \item[(b)] Suppose that 
    \[
    L_k\le L, \sigma_k\le\sigma, g_{1,k}\le g_1, \text{and }~b_k(x_k)\le\bar b,
    \]
    for all $k<T$. Define $d=\sqrt K\sigma\bar b$, $\Lambda=L+\sqrt K\sigma g_1$, and $\theta=\sqrt{L^2+K\sigma^2g_1^2}$. Then $\theta\le\Lambda$, and the following bounds hold:  $r_k^{\mathrm{dir}}\le d\sum_{j<k}\Lambda^j$ and $r_k^{\mathrm{loc}}\le d\sum_{j<k}\theta^j$.
    %\[
    %r_k^{\mathrm{dir}}\le d\sum_{j<k}\Lambda^j, \qquad r_k^{\mathrm{loc}}\le d\sum_{j<k}\theta^j.
   % \]
    Moreover, if $\Lambda<1$, then $r_k^{\mathrm{dir}}\le d/(1-\Lambda)$. If $\theta<1$, then $r_k^{\mathrm{loc}}\le\bar r$ for all $k\le T$, where $\bar r$ is the nonnegative root of $(1-\theta^2)r^2-2K\sigma^2g_1\bar b\,r-K\sigma^2\bar b^2=0$.
    \item[(c)] For a fixed nominal trajectory and $T$, $r^{\mathrm{loc}}_T\le r^{\mathrm{dir}}_T=O\big((\log(1/\delta))^{T/2}\big)$ as $\delta\to0$.
\end{enumerate}
\end{corollary}
\begin{proof}
(a)~Consider the functions $\phi_k(r):=\sqrt{L_k^2r^2+K\sigma_k^2(b_k(x_k)+g_{1,k}r)^2}$ and $\psi_k(r):= L_kr+\sqrt{K}\sigma_k(b_k(x_k)+g_{1,k}r)$.
%\[
%\phi_k(r):=\sqrt{L_k^2r^2+K\sigma_k^2(b_k(x_k)+g_{1,k}r)^2}
%\]
%and 
%\[
%\psi_k(r):= L_kr+\sqrt{K}\sigma_k(b_k(x_k)+g_{1,k}r).
%\]
Both maps are nondecreasing on $[0,\infty)$. Then $\phi_k(r)\le\psi_k(r)$, for all $r\geq 0$. Hence, induction gives $r_{k+1}^{\mathrm{loc}}=\phi_k(r_{k}^{\mathrm{loc}})\leq\phi_k(r^{\mathrm{dir}}_k)\leq\psi_k(r^{\mathrm{dir}}_k)=r^{\mathrm{dir}}_{k+1}$.%r_k^{\mathrm{loc}}\le r^{\mathrm{dir}}_k

(b)~The direct recursion gives $r_{k+1}^{\mathrm{dir}}\le\Lambda r_k^{\mathrm{dir}}+d$; iterate and sum. For localization, $\phi_k\le\bar\phi$ with $\bar\phi(r):=\norm{(Lr,\sqrt{K}\sigma(\bar b+g_1r))}\le\theta r+\sqrt K\sigma\bar b$ by the triangle inequality, and $\bar\phi$ is nondecreasing. If $\theta<1$, then there exists a $\bar r$ satisfying $\bar\phi(\bar r)=\bar r$, and induction gives $r_{k+1}\le\bar\phi(r_k)\le\bar\phi(\bar r)=\bar r$.
(c)~Equation~\eqref{eq:Kt} gives $K=O(\log(1/\delta))$ as $\delta\to0$. Unrolling~\eqref{eq:triangle} shows that $r^{\mathrm{dir}}_T$ is a polynomial of degree at most $T$ in $\sqrt K$.
\end{proof}

The ordering in part~(a) compares shared certificate parameters. Independently minimizing terminal radii does not by itself establish pointwise ordering of the resulting tubes. In part~(b), if $\sigma=0$ or $\bar b=0$, both recursions remain zero from $r_0=0$; when $\theta<1$, the stationary-radius equation also gives $\bar r=0$. Under the uniform coefficient bounds, $\Lambda<1$ and $\theta<1$ give the respective uniform radius bounds over $k\le T$. Since $K_{\delta/T}$ increases with $T$, these are not infinite-horizon guarantees. Section~\ref{sec:app} illustrates $\theta<1<\Lambda$. 

The radii in~\eqref{eq:triangle} and~\eqref{eq:locrec} are continuous functions of $b_0(x_0),\dots,b_{T-1}(x_{T-1})$ and $(x_0,\vec{d}_k)\mapsto b_k(x_k)=g_{0,k}+g_{1,k}\norm{x_k}$ is continuous, so Lemma~\ref{lem:union} applies. Minimizing over a finite grid of $\varepsilon$ preserves continuity.

Both recursions in~\eqref{eq:triangle} and~\eqref{eq:locrec} produce finite radii for every finite horizon. Direct propagation offers a transparent construction using one-step concentration; localization uses dynamic moment and stopping-time analysis to reduce accumulation conservatism. Both use global Lipschitz and noise-growth bounds, so improved accumulation does not eliminate spatial conservatism.

%Neither theorem requires a small-gain condition; these conditions are used only to bound the growth of the resulting radii. Specifically, $\Lambda<1$ and $\theta<1$ give uniform bounds over the selected horizon, not necessary conditions for stochastic stability. Since $K_{\delta/T}$ increases with $T$, these are not infinite-horizon guarantees. Section~\ref{sec:app} illustrates $\theta<1<\Lambda$.

\begin{remark}[Additive noise and tuning]\label{rem:additive}
If $g_{1,k}\equiv0$, then $\rho_k=b_k(x_k)$ does not depend on the radius, localization is unnecessary, and the same argument at level $\delta$ instead of $\delta/T$ recovers the fixed-terminal-time additive-noise bound of~\cite{LJC26a}; this replacement alone does not certify simultaneous coverage. All radii are deterministic, so $\varepsilon$ in~\eqref{eq:K}, and a nonuniform split of $\delta$ across the $T$ steps, can be chosen by minimizing the radius numerically without affecting validity. In Section~\ref{sec:app} the minimizing $\varepsilon$ is about $0.97$, considerably larger than the common default $0.5$.
\end{remark}

\section{Sharpness of the Confidence Exponent}\label{sec:tails}
We consider the benchmark example and demonstrate that the exponent in $O\big((\log(1/\delta))^{T/2}\big)$, with $T\geq 1$, is not an artifact of our construction.
\begin{example}\label{ex:product}
Let $n=m=1$ and consider $X_{t+1}=X_t(1+w_t)$ with $w_t\sim\mathcal{N}(0,\sigma^2)$ i.i.d.\ and $x_0\ne0$. Then, Assumptions~\ref{ass:lip}--\ref{ass:noise} hold with $L_t=1$, $g_{0,t}=0$, $g_{1,t}=1$. The nominal trajectory is $x_t\equiv x_0$ and the deviation is $e_t=x_0\big(\prod_{k<t}(1+w_k)-1\big)$.
\end{example}

\begin{proposition}\label{prop:tails}
In Example~\ref{ex:product}, the following statements hold:
\begin{enumerate}
    \item[(i)] $\mathbb{E}[e^{\lambda e_2}] < \infty$ if and only if $|\lambda x_0| < 1/\sigma^2$, and $\mathbb{E}[e^{\lambda e_3}] = \infty$ for every $\lambda \ne 0$.
    \item[(ii)] Fix $T \ge 1$ and $c \in (0, \sigma\sqrt{2/T})$. There exists $\delta_0 \in (0,1)$ such that for every $\delta \in (0, \delta_0)$, any method for obtaining $r^{\mathrm{met}}$ satisfying $\mathbb{P}(|e_T| \le r^{\mathrm{met}}) \ge 1-\delta$ must obey
    \[
    r^{\mathrm{met}} \ge |x_0|\bigl[(1+c\sqrt{\log(1/\delta)})^T - 1\bigr].
    \]
    In particular, $r^{\mathrm{met}} = \Omega\bigl((\log(1/\delta))^{T/2}\bigr)$.
\end{enumerate}
\end{proposition}
\begin{comment}
The proof of $(ii)$ follows from this observation.
\begin{lemma}\label{lem: quantile_bound}
Let $X\in\mathbb{R}$ be a random variable and $\rho \in \mathbb{R}$. If $\mathbb{P}(X > \rho) > \delta$, then every $r^{\mathrm{met}}$ with $\mathbb{P}(X \le r^{\mathrm{met}}) \ge 1 - \delta$ satisfies $r^{\mathrm{met}} \ge \rho$.
\end{lemma}
\begin{proof}
Suppose $r < \rho$. Then since $\{X > \rho\}\subseteq\{X > r\}$,  %the event $\{X > \rho\}$ is a subset of $\{X > r\}$, so $\mathbb{P}(X > r) \ge \mathbb{P}(X > \rho) > \delta$
%Taking complements, this implies
we get the contradiction $\mathbb{P}(X \le r^{\mathrm{met}}) = 1 - \mathbb{P}(X > r^{\mathrm{met}}) < 1 - \delta$.
%which contradicts the assumption that $\mathbb{P}(X \le r) \ge 1 - \delta$. Therefore, we must have $r \ge \rho$.
\end{proof}    
\end{comment}

\begin{proof}
(i)~For $t=2$, $e_2/x_0=(w_0+(1+w_0)w_1)$. Thus, for $s=\lambda x_0$, conditioning on $w_0$ gives $\E[e^{se_2/x_0}|w_0]=\exp(sw_0+s^2\sigma^2(1+w_0)^2/2)$, which is integrable against the $\mathcal{N}(0,\sigma^2)$ density iff $s^2\sigma^2<1/\sigma^2$. For $t=3$, since $e_3/x_0=(w_2+(1+w_2)e_2/x_0)$, conditioning on $w_2$ and applying the previous statement with $s(1+w_2)$ in place of $s$ shows that the conditional expectation is infinite on the event $\{|s(1+w_2)|\ge1/\sigma^2\}$, which has positive probability for every $s\ne0$.

(ii)~Let $a=c\sqrt{\ell_\delta}$ with $\ell_\delta=\log(1/\delta)$ and consider $E_a=\{w_k\ge a,\ k<T\}$. On $E_a$, $\prod_{k<T}(1+w_k)\ge(1+a)^T$, and hence $|e_T|\ge\rho_\delta:=|x_0|[(1+a)^T-1]$. From~\cite[Prop.~2.1.2]{Ver18}, for $a\ge\sqrt2\sigma$, since $\Prob(w_k\ge a)\ge\frac{\sigma}{2a\sqrt{2\pi}}e^{-a^2/(2\sigma^2)}$, we obtain $\Prob(E_a)\ge C\,\ell_\delta^{-T/2}\delta^{\gamma}$ with $\gamma=Tc^2/(2\sigma^2)<1$ and $C>0$ independent of $\delta$. Because $\delta^{\gamma-1}\ell_\delta^{-T/2}\to\infty$ as $\delta\to0$, for sufficiently small $\delta$, $\Prob(E_a)>\delta$. For $r^{\mathrm{met}}<\rho_\delta$, $\Prob(|e_T|>r^{\mathrm{met}})\ge\Prob(E_a)>\delta$, a contradiction.
\end{proof}
\begin{figure}[t]
\centering
\includegraphics[width=0.5\columnwidth]{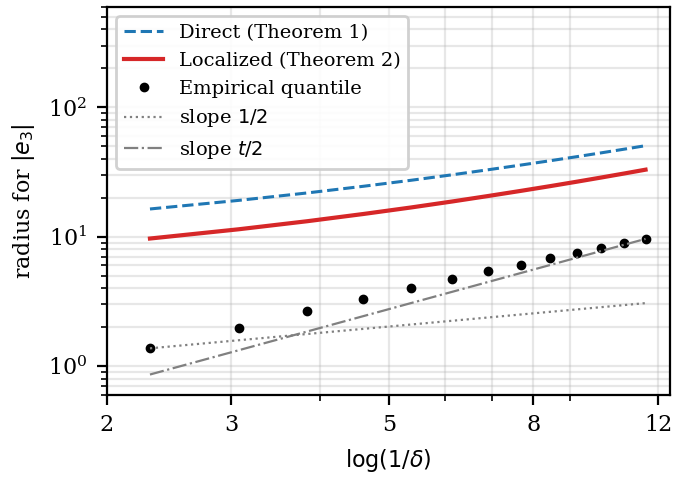}
\caption{Confidence dependence for Example~\ref{ex:product} ($\sigma=0.5$, $x_0=1$, $t=3$): certified radii of Theorems~\ref{thm:direct} and~\ref{thm:loc} and the empirical $(1-\delta)$-quantile of $|e_3|$, with reference slopes $1/2$ and $t/2$.}
\label{fig:tail}
\end{figure}

Part~(i) shows that a direct AMGF propagation fails: the hypothesis of Lemma~\ref{lem:amgf}(b) is violated at $t=2$ and the AMGF is infinite at $t=3$. Part~(ii) shows that this is not an artifact of the proof technique. Since the radius is allowed to depend on the nominal trajectory, the bound applies to every construction of the form in Lemma~\ref{lem:union}. For each fixed $T$, Example~\ref{ex:product} forces the exponent $T/2$, matching Corollary~\ref{cor:props}(c), that is, both $r^{\mathrm{loc}}_T$ and $r^{\mathrm{dir}}_T$ are $\Theta\big((\log(1/\delta))^{T/2}\big)$ for this example,
as $\delta\to0$. Sharpness here concerns the power of $\log(1/\delta)$ as $\delta\to0$; it asserts neither matching constants nor optimal radii for individual systems, and does not take $T\to\infty$ simultaneously. Individual systems satisfying Assumptions~\ref{ass:lip}--\ref{ass:noise} can have lighter tails; for example, additive noise ($g_{1,k}\equiv0$) keeps sub-Gaussian scaling.

Fig.~\ref{fig:tail} illustrates the effect for $\sigma=0.5$, $x_0=1$, and $t=3$, using $2\times10^7$ simulated paths of Example~\ref{ex:product}. Over $\delta\in[10^{-5},10^{-1}]$ the empirical $(1-\delta)$-quantile of $|e_3|$ grows with a log--log slope of 1.1--1.3 in $\log(1/\delta)$, far above the sub-Gaussian slope $1/2$; the asymptotic exponent $t/2=1.5$ is established analytically by Proposition~\ref{prop:tails}(ii), rather than by this finite confidence sweep. The certified radius of Theorem~\ref{thm:loc} (Section~\ref{sec:tubes}) tracks this growth, and its ratio to the empirical quantile decreases from 7.1 at $\delta=10^{-1}$ to 3.4 at $\delta=10^{-5}$.

\section{Numerical Examples}\label{sec:numerics}

\subsection{Nonlinear vector dynamics}\label{sec:nonlinear}
Consider the two-dimensional system
\begin{equation}\label{eq:tanh}
X_{k+1}=a_k\tanh(AX_k)+\omega_k\operatorname{diag}(X_k)w_k,
\end{equation}
where $\tanh$ acts componentwise,
\[
A=\tfrac12\begin{bmatrix}1.2&-0.7\\0.9&0.5\end{bmatrix},\quad
\begin{aligned}
a_k&=1-0.5\sin(0.05(k+90)),\\
\omega_k&=0.2+0.05\cos(0.05(k+90)),
\end{aligned}
\]
and $w_k=0.3\xi_k$, where the $\xi_k$ are independent over time with independent Rademacher components. We initialize $x_0=(1,1)$ at the start of this shifted coefficient window and take $T=40$, $\delta=0.05$. Global bounds are $L_k=a_k\|A\|_2\in[0.702,1.148]$, $g_{0,k}=0$, $g_{1,k}=\omega_k$, and $\sigma_k=0.3$. %Over this window $L_k\in[0.702,1.148]$, so the sufficient uniform small-gain condition of Corollary~\ref{cor:props}(b) fails. Nevertheless, 
Hence, Theorem~\ref{thm:loc} gives a finite simultaneous tube, using one $K_{\delta/40}$ and $\varepsilon=0.95$ selected on the same grid as below.

\begin{figure}[t]
\centering
\includegraphics[width=0.5\columnwidth]{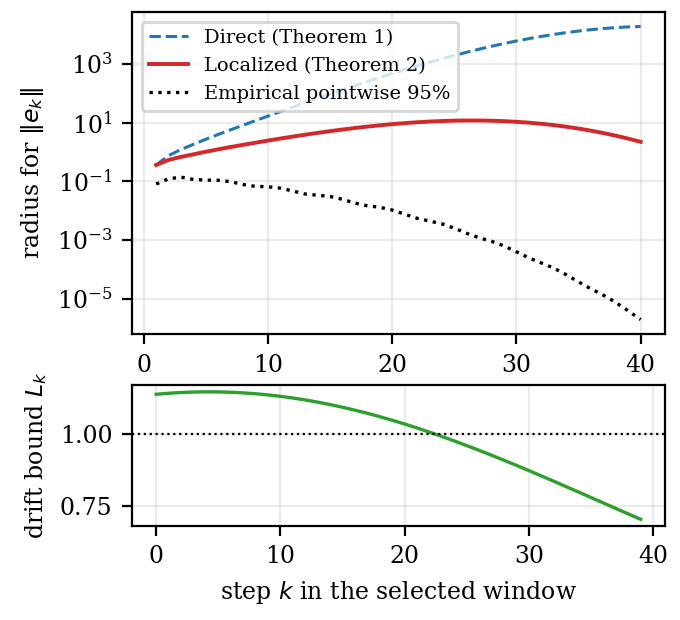}
\caption{Nonlinear vector benchmark. Top: simultaneous certificates over $T=40$ and empirical pointwise 95\% deviation quantiles. Bottom: global drift bound $L_k$; the dotted line marks one.}
\label{fig:nonlinear}
\end{figure}

Figure~\ref{fig:nonlinear} compares the certificates with pointwise empirical quantiles from $2\times10^5$ paths (seed 2028). No simulated path exits either tube; this is an empirical observation, not a zero-risk guarantee. The empirical 95\% quantile of $\max_{1\le k\le40}\|e_k\|/r_k$ is 0.228, giving a same-shape simultaneous ratio of 4.38. The terminal localized radius is 2.21 versus $1.88\times10^4$ for the direct method, but the global drift bound remains very conservative relative to the terminal empirical quantile $1.96\times10^{-6}$. This benchmark illustrates applicability to coupled nonlinear dynamics with drift bounds crossing one, rather than pointwise tightness or infinite-horizon stability. The estimate $\norm{\beta_k(e)}\le a_k\norm{A}\norm{e}$ discards the evolving direction of the deviation and local Jacobian information. Meanwhile, purely multiplicative noise decreases with the state magnitude. Approaching zero does not strengthen $\tanh$ saturation: its derivative tends to one. The same-shape statistic tests the entire tube and does not measure its pointwise conservatism at the terminal step. More informative trajectory-local or metric-dependent bounds are left to future work.

\subsection{Advertising response}\label{sec:app}

We consider a discrete-time Vidale--Wolfe model~\cite{VW57,Sethi77} with proportional sales shocks,
\begin{equation}\label{eq:vw}
s_{t+1}=(1-\lambda-\alpha u_t)\,s_t+\alpha u_t+(\gamma_0+\gamma_1s_t)\,w_t,
\end{equation}
where $s_t$ is weekly sales as a fraction of market potential, $u_t\in\mathcal{U}=[0,1]$ is advertising intensity, $\lambda$ is the decay rate, $\alpha$ the response coefficient, and $w_t\sim\mathcal{N}(0,1)$. The term $\gamma_1s_t$ models shocks proportional to sales volume and $\gamma_0$ a baseline shock. If $1-\lambda-\alpha\ge0$, then Assumption~\ref{ass:lip} holds with $L_t=1-\lambda$, Assumption~\ref{ass:gain} with $g_{0,t}=\gamma_0$, $g_{1,t}=\gamma_1$, and Assumption~\ref{ass:noise} with $\sigma_t=1$. The drift is bilinear in $(s,u)$ and affine in $s$ for a fixed input; it is not Lipschitz in $u$ uniformly in $s$, which is why Assumption~\ref{ass:lip} asks only for continuity in the input. Gaussian shocks can move $s_t$ outside $[0,1]$, so we analyze~\eqref{eq:vw} as a stochastic model on $\R$; $[0,1]$ is the physically meaningful range of the nominal model, which stays in it. In the simulations below, no path leaves $[0,1]$.

\emph{Computing the reachable set.} For $s\in[0,1]$ the drift is nondecreasing in $s_t$ and in $u_t$, nominal trajectories stay in $[0,1]$, and the radius of Theorem~\ref{thm:loc} is nondecreasing in each $b_k(x_k)=\gamma_0+\gamma_1x_k$. For $\mathcal{X}_0=[\underline{s},\overline{s}]\subseteq[0,1]$, the set of Lemma~\ref{lem:union} therefore satisfies $\mathcal{T}^\cup_{\delta,t}\subseteq[x^-_t-r_t^+,\;x^+_t+r^+_t]$, where $x^+$ and $x^-$ are the nominal trajectories from $(\overline{s},u\equiv1)$ and $(\underline{s},u\equiv0)$ and $r^+_t$ is the radius along $x^+$. The upper endpoint is exact. Two nominal simulations suffice, which avoids a separate reachability computation for the nominal system.

\emph{Setup.} We use $\lambda=0.08$, $\alpha=0.10$, $\gamma_0=0.002$, $\gamma_1=0.03$, $s_0=0.2$, a 52-week horizon with six-week flighting ($u_t=1$ and $u_t=0.2$ alternating), and $\delta=0.05$. The parameters are illustrative; this is a model-based certificate, not a data-calibrated forecast. The nominal trajectory represents sales under the campaign with its random shocks removed. We compute the tubes of Theorems~\ref{thm:direct} and~\ref{thm:loc} for the horizon $T=52$, that is, with the single constant $K_{\delta/52}$, so that each holds simultaneously for all $k\le52$. The parameter $\varepsilon$ is fixed in advance by minimizing each tube's terminal radius on a grid, which gives $\varepsilon\approx0.97$. We compare the tubes with the empirical weekly 95\% quantile of $|e_k|$ and with the empirical probability of ever leaving the tube, using $4\times10^5$ simulated paths. The scripts use NumPy \texttt{default\_rng} with seed 2027 (seed 1 for the tail experiment) and a 70-point uniform $\varepsilon$ grid from 0.30 to 0.99.

\begin{figure}[t]
\centering
\includegraphics[width=0.50\columnwidth]{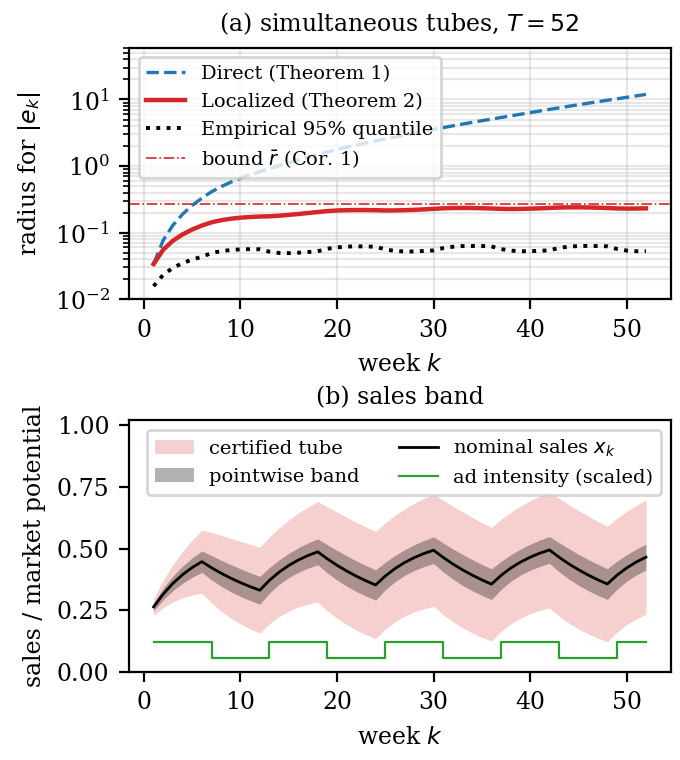}
\caption{Vidale--Wolfe example. (a) Simultaneous tubes of Theorems~\ref{thm:direct} and~\ref{thm:loc} for $T=52$ and the empirical weekly 95\% quantile of $|e_k|$; the dash-dotted line is the bound $\bar r$ of Corollary~\ref{cor:props}(b). (b) Nominal sales, the certified tube of Theorem~\ref{thm:loc}, valid simultaneously for all $k\le52$ with probability at least 0.95, and the pointwise empirical 95\% band.}
\label{fig:vw}
\end{figure}

\emph{Results.} The localized tube is 2.2 times the empirical weekly quantile at $k=1$, 2.7 at four weeks, and 4.4 at 52 weeks (Fig.~\ref{fig:vw}). Only 15 of $4\times10^5$ paths ever leave it, an empirical probability of $3.75\times10^{-5}$ against the certified $0.05$. A simultaneous comparison scales the whole tube: the empirical 95\% quantile of $\max_{1\le k\le52}|e_k|/r_k$ is $0.545$, giving a factor of 1.8 relative to the smallest uniformly rescaled tube of the same shape with empirical 95\% simultaneous coverage. The plotted tube uses the stated schedule; the construction applies to every admissible deterministic schedule, with its corresponding nominal trajectory. Separate weekly certificates give smaller pointwise radii but do not jointly provide 95\% coverage.

For $T=52$, $\theta\approx0.93<1$ gives $r_k\le\bar r\approx0.27$ for $k\le52$. With the uniform input-range bound $L=0.92$, the direct method has $\Lambda\approx1.05>1$: its radius exceeds 200 times the empirical quantile at week 52. Specializing instead to the prescribed schedule with $L_k=0.92-0.1u_k$ reduces the terminal direct and localized radii to 2.154 and 0.151, respectively, a 14.2-fold improvement. This sensitivity check exploits the known campaign, whereas $L=0.92$ holds uniformly over the admissible input range; both comparisons use the prescribed finite horizon.

Conservatism arises from the AMGF concentration constant, the union bound, and the uniform drift bound. To interpret the certificate operationally, let $\ell_k$ be a minimum sales target and $c_k$ an upper sales threshold representing available capacity. If $x_k-r_k\ge\ell_k$ and $x_k+r_k\le c_k$ at every week, then the model certifies simultaneous satisfaction of these thresholds with probability at least 0.95. This permits screening a prescribed campaign against planning requirements; a failed test may reflect a conservative tube and does not establish that the campaign is infeasible. The experiment evaluates a given schedule, rather than optimizing advertising or inventory decisions.

\section{Conclusion}

We developed two sequential tube constructions for multiplicative sub-Gaussian noise. Direct propagation offers a transparent one-step concentration argument; localized AMGF propagation uses stopping-time analysis to preserve quadratic accumulation.

Both certify simultaneous reachability at arbitrary finite horizons and attain the sharp worst-case confidence exponent $T/2$. Their sufficient boundedness conditions concern the prescribed horizon, and both retain conservatism from global spatial bounds. The nonlinear and advertising examples illustrate these limitations and practical benefits. Tube-local moduli and feedback design are directions for future work.
%
%
%
%%%%%%%%%%%%%%%%%%%%%%%%%%%%%%%%%%%%%%%%%%%%%%%%%%%%%%%%%%%%%%%%%%%%%%%%%%%%%%%%
%
\bibliographystyle{IEEEtran}
\bibliography{references}

\end{document}